\documentclass[a4paper,11pt,oneside]{article}
\pdfoutput=1
\RequirePackage{amsmath, amsthm, amssymb, mathtools, mathrsfs}
\RequirePackage{natbib}
\RequirePackage{tikz,tikz-cd}
\usetikzlibrary{patterns}

\usepackage{algorithm}
\usepackage{algpseudocode}

\usepackage[margin=1in]{geometry}
\usepackage{libertine}
\usepackage{courier}
\usepackage{mathpazo}
\usepackage{xcolor}
\usepackage{pifont}
\usepackage{authblk}
\usepackage[backref=page]{hyperref}
\usepackage{enumerate}

\usepackage{titlesec}

\definecolor{wred}{rgb}{0.533333,0.10980,0.15686}
\definecolor{wredlight}{rgb}{0.788, 0.11, 0.157}

\definecolor{darkbrown}{RGB}{170,100,0} 
\definecolor{darkdarkbrown}{RGB}{110,70,0} 
\titleformat{\section}
{\color{wred}\normalfont\Large\bfseries}
{\color{wred}\thesection}{1em}{}
\titleformat{\subsection}
{\color{wred}\normalfont\Large\bfseries}
{\color{wred}\thesubsection}{1em}{}

\hypersetup{
	colorlinks=true,
  linkcolor=wredlight,
  citecolor=wredlight,
  filecolor=wredlight,
  urlcolor=wredlight
}

 \renewcommand*{\backrefalt}[4]{%
    \ifcase #1%
     \or (page:~#2)%
     \else (pages:~#2)%
    \fi%
    }

    \makeatletter
\def\@fnsymbol#1{\ensuremath{\ifcase#1\or \dagger\or \ddagger\or
   \mathsection\or \mathparagraph\or \|\or **\or \dagger\dagger
   \or \ddagger\ddagger \else\@ctrerr\fi}}
    \makeatother

\newtheorem{theorem}{Theorem}[section]
\newtheorem{lemma}{Lemma}[section]
\newtheorem{definition}{Definition}[section]
\newtheorem{proposition}{Proposition}[section]

\newtheorem{remark}{Remark}[section]

\providecommand{\keywords}[1]
{
  \small	
  \textbf{\textit{Keywords---}} #1
}

\DeclareMathOperator{\polylog}{polylog}

\newcommand{\set}[1]{\left\{ #1 \right\}}

\DeclarePairedDelimiter\floor{\lfloor}{\rfloor}

\newcommand{\eqdef}{\doteq}

\newcommand{\bbP}{\mathbb{P}}

\newcommand{\bbN}{\mathbb{N}}

\newcommand{\trn}{^\intercal}
\newcommand{\abs}[1]{\left| #1 \right|}
\newcommand{\nrm}[1]{\left\Vert #1 \right\Vert}

\newcommand{\PR}[2][]{\mathbb{P}_{#1}\left( #2 \right)}
\newcommand{\E}[2][]{\mathbb{E}_{#1}\left[ #2 \right]}

\newcommand{\eps}{\varepsilon}
\newcommand{\bigO}{\mathcal{O}}
\newcommand{\kl}[2]{D\left(#1 \| #2\right)}

\newcommand{\calX}{\mathcal{X}}

\newcommand{\calH}{\mathcal{H}}

\newcommand{\calZ}{\mathcal{Z}}
\newcommand{\calP}{\mathcal{P}}
\newcommand{\calE}{\mathcal{E}}

\newcommand{\calB}{\mathcal{B}}

\newcommand{\calW}{\mathcal{W}}

\newcommand{\calL}{\mathcal{L}}
\newcommand{\calG}{\mathcal{G}}

\newcommand{\rnd}{^{\mathsf{rnd}}}
\newcommand{\emp}{^{\mathsf{emp}}}

\title{\vspace{-2.0cm} Mixing-Agnostic Estimation of Markov Chains}

\begin{document}

\author[1]{Elia Bensimon \thanks{email: eliadavi@post.bgu.ac.il. 
}}
\affil[1]{Department of Computer Science, Ben-Gurion University of the Negev, Israel}
\date{\today}

\author[1]{Aryeh Kontorovich \thanks{email: karyeh@cs.bgu.ac.il. 
}}

\author[2]{Geoffrey Wolfer \thanks{email: wolfer@go.tuat.ac.jp. Initiated and led the research. 
}}
\affil[2]{Department of Electrical Engineering and Computer Science, Tokyo University of Agriculture and Technology, Tokyo}
\date{\today}

\maketitle

\begin{abstract}
    We study the estimation of a finite-state Markov chain from a single trajectory under the R\'enyi divergence rate of order 1/2. We discover that at fixed accuracy and confidence, the minimax trajectory length scales linearly in the number of transition parameters, up to logarithmic factors. In particular, we construct an efficiently computable estimator that achieves the upper bound without requiring any control of the unknown chain's mixing time, hitting times, or spectral gap.
\end{abstract}

\keywords{Ergodic Markov chain; single trajectory model; R\'enyi divergence rate; minimax theory}


\section{Introduction}
\label{section:introduction}
Estimating the transition matrix of a finite Markov chain from a single trajectory is a classical problem in statistics \citep{billingsley1961statistical}. 
Its finite sample complexity, measured in terms of the length a single trajectory, depends on how the estimation error is measured. 
For instance, under the operator infinity norm, the error is governed by the worst-estimated row \citep{wolfer2021}. 
However, a long trajectory may yield few departures from some states, and the number of observations needed for accurate estimation of properties of the unknown chain.

In particular, using such a bound to choose a trajectory length requires quantitative information about the mixing or hitting properties of the chain that generated the data. 
Estimating this information from the same trajectory is itself known to be a hard statistical problem. 
Even for reversible chains, estimating the absolute spectral gap to constant relative accuracy can require a trajectory whose length grows inversely with the gap \citep{hsu2019}. 
The analogous difficulty arises for the pseudo-spectral gap in the nonreversible setting \citep{wolfer2024improved}. 
Can we estimate the transition matrix under a loss for which the required trajectory length is uniform over the mixing properties of the chain?

Here, we show that the order-$1/2$ R\'enyi divergence rate admits such guarantees. 
This loss measures how quickly the affinity between the trajectory laws induced by two kernels decays with trajectory length \citep{kazakos1978bhattacharyya,rached2001renyi,pmlr-v75-daskalakis18a}. 
On a known strongly connected support graph, a rounded empirical transition matrix achieves finite-sample bounds both in expectation and with high probability. 
The bounds hold for every initial distribution and depend on the size of the support graph, with no dependence on mixing times, hitting times, or spectral gaps.

\subsection{Notation}
\label{section:notation}

Throughout this paper, we denote by $\bbN = \{1,2,3, \dots\}$ the set of natural integers, and we introduce a strongly connected digraph $(\calX, \calE)$ where $\calX$ is a finite set of vertices of size $\abs{\calX}$, and $\calE \subset \calX^2$ a set of directed edges of size $\abs{\calE}$.
For $x\in \calX$, we denote $\deg^+(x) \eqdef |\{x' \in \calX \colon (x,x') \in \calE\}|$ the out-degree of $x \in \calX$, and define the maximum out-degree,
\begin{equation*}
\Delta^+
\eqdef
\max_{x\in\calX}\deg^+(x).
\end{equation*}
We define $\calP(\calX)$ the set of probability distributions over $\calX$, and $\calW(\calE)$ the set of row-stochastic transition matrices whose support is $\calE$.
\begin{equation*}
    \calP(\calX) \eqdef \set{ \mu \in [0,1]^\calX \colon \sum_{x \in \calX} \mu(x) = 1}, \;\; \calW(\calE) \eqdef \set{ P \in (0,1]^\calE, \forall x \in \calX, \sum_{x' \colon (x,x')\in \calE } P(x,x') = 1 }.
\end{equation*}

\subsection{Problem statement}
\label{section:problem-statement}

We let $P \in \calW(\calE)$ be an unknown irreducible transition matrix, and for $n \in \bbN$, we observe a single trajectory
\begin{equation*}
    X_0, X_1, \ldots, X_n,
\end{equation*}
generated according to the unknown $P$ and an unknown arbitrary initial distribution $X_0 \sim \mu_0 \in \calP(\calX)$.
Denote by
$\mathbb{P}_{\mu_0,P}^{(n)}$ and $\mathbb{P}_{\mu_0,P'}^{(n)}$ the respective
laws of $X_0, \dots, X_n$ under two Markov transition matrices $P$ and $P'$ in $\calW(\calE)$. 
When $\mu_0$ is fully supported, we recall the order-$1/2$ R\'enyi divergence rate between the two processes
\begin{equation*}
    R_{1/2}(P,P')
    =
    \lim_{n \to \infty}
    \frac{1}{n}
    D_{1/2}\left(
        \mathbb{P}_{\mu_0,P}^{(n)}
        \mathrel{\Vert}
        \mathbb{P}_{\mu_0,P'}^{(n)}
    \right),
\end{equation*}
where for two probability distributions $\theta$ and $\nu$ on a finite set $\calZ$,
the order-$1/2$ R\'enyi divergence is defined by
\begin{equation*}
    D_{1/2}\left(\theta \mathrel{\Vert} \nu\right)
    \eqdef
    -2\log\left(
        \sum_{z \in \calZ}\sqrt{\theta(z)\nu(z)}
    \right),
\end{equation*}
with the convention that $-\log 0 = +\infty$.
Note that the limit is independent of $\mu_0$.
Further defining the entry-wise geometric-mean matrix
\begin{equation*}
    B(P,P')(x,x')
    \eqdef (\sqrt{P  \odot P'})(x,x') = 
    \sqrt{
        P(x,x')P'(x,x')
    },
\end{equation*}
the order-$1/2$ R\'enyi divergence rate between the two Markov chains can be re-expressed \citep[Lemma~1]{rached2001renyi} as
\begin{equation}
\label{equation:renyi-half-rate}
    R_{1/2}(P,P')
    \eqdef
    -2\log
    \rho\bigl(B(P,P')\bigr),
\end{equation}
where $\rho(\cdot)$ denotes the spectral radius. 
The right-hand side of \eqref{equation:renyi-half-rate} is well-defined even when $\mu_0$ is not fully supported and will serve as our notion of loss.
Our goal is to estimate $P$ from the single observed trajectory under the loss $R_{1/2}(P,\widehat P_n)$
where $\widehat P_n$ is any estimator measurable with respect to $X_0,\ldots,X_n$.
Specifically, we study both the rate of convergence of the expected risk
\begin{equation*}
    \inf_{\widehat{P}_n} \sup_{\mu_0 \in \calP(\calX), P \in \calW(\calE)} \E[\mu_0,P]{
        R_{1/2}(P,\widehat P_n)
    }
\end{equation*}
in the minimax framework, and the high-probability sample complexity, here measured in terms of the trajectory length, and given for $\eps, \delta \in (0,1)$ by 
\begin{equation*}
n_0(\eps, \delta) \eqdef \min \set{ n \in \bbN \colon \inf_{\widehat{P}_n} \sup_{\mu_0 \in \calP(\calX), P \in \calW(\calE)} \PR[\mu_0,P]{
R_{1/2}(P,\widehat{P}_n)>\eps
}
\leq\delta }.
\end{equation*}

\subsection{Related work}
\label{section:related-work}

A complete review of the statistical estimation problem is beyond the scope of this article; we focus below on the closest references addressing the finite sample analysis.

\citet{sart2014estimation} obtained mixing-risk bounds for transition kernel estimation, but under a Hellinger-type loss that weighs each row by the observed frequency of visits to the corresponding state. In contrast, our loss is defined by the two transition kernels alone. 
 \citet{hao2018learning} studied stationary weighted $f$-divergence expected risk, for which they obtained finite sample convergence rates.
\citet{wolfer2021} were the first to analyze the estimation problem in high probability, with respect to the infinity norm over matrices and discovered that the sample complexity under this loss may necessarily involve the minimum stationary probability and the pseudo-spectral gap of the unknown chain.
\citet{pmlr-v132-chan21a} replaced the dependence in the pseudo-spectral gap by the $k$-cover time of the chain.
More recently \citet{wolfer2024empirical} obtained fully empirical confidence under the infinity norm, that can adaptively leverage sparsity of the connection graph.

A related problem is that of identity testing of a Markov chain from the perspective of distribution testing \citep{canonne2022topics} extended to Markov processes. Determine whether a single trajectory of observations was sampled from a reference transition matrix or one that is $\eps$-separated from this reference. This problem has been investigated under two notions of loss. The line of research of \citet{pmlr-v75-daskalakis18a, pmlr-v99-cherapanamjeri19a, pmlr-v151-fried22a, wolfer2023geometric} sets out to analyze the question with respect to a notion of discrepancy between Markov chains that was introduced and investigated first by \citet{kazakos1978bhattacharyya}. This is the notion of loss we use in the present work. A competing program was started with respect to the infinity norm  \citep{wolfer2026minimax, pmlr-v132-chan21a}. One advantage of the distance considered by \citet{kazakos1978bhattacharyya} is that the sample complexity can be made independent of hitting or mixing properties of the chain \citep{pmlr-v99-cherapanamjeri19a}. This serves as motivation for the present work.

Finally, for mixing independent results, but somewhat orthogonal to our goal, we mention \citet{han2023optimal}, who for the related problem of next-symbol prediction obtain mixing independent guarantees under KL loss. 

\subsection{Main contributions}
\label{section:main-contributions}

We show that the minimax trajectory length for estimating the transition matrix of an irreducible Markov chain over a connection digraph $(\calX, \calE)$ from a single trajectory of observations $X_0, X_1, \dots, X_n$ started from an arbitrary initial state with respect to $R_{1/2}$ down to precision $\eps$ is upper bounded (Theorem~\ref{theorem:minimax-upper-bound}) by
\begin{equation*}
n_0(\eps, \delta) \in \bigO \left( \frac{\abs{\calE}}{\eps} \polylog(\abs{\calX}, 1/\eps, 1/\delta) \right),
\end{equation*}
where $\polylog$ is a poly-logarithmic function of its arguments. In particular, the bound can leverage sparsity properties of the connection graph $(\calX, \calE)$, and does not involve mixing or hitting properties of the unknown chain.
We provide an efficiently computable estimator achieving the upper bound in Definition~\ref{definition:estimator},
and construct a corresponding lower bound $\Omega(|\calX|^2/\eps)$ (Theorem~\ref{theorem:minimax-lower-bound}) for a family of dense transition matrices, demonstrating that our upper bound is generally unimprovable up to a poly-logarithmic factor.

\section{Upper bounds}
\label{section:upper-bounds}
In this section, we introduce an estimator for a transition matrix based on a single trajectory of observations.

\begin{definition}[Estimator $\widehat{P}_n\rnd$]
\label{definition:estimator}
For $n \geq 1$, and for a trajectory $X_0, X_1, \dots, X_n \sim P$ and $(x,x') \in \calE$, let us define the transition counts from $x$ to $x'$ and visits counts to $x$ respectively as,
\begin{equation*}
N_{xx'}
\eqdef
\sum_{t=0}^{n-1}
1 \set{X_t=x, X_{t+1}=x'}, \qquad N_x
\eqdef
\sum_{x':(x,x')\in\calE}N_{xx'},
\end{equation*}
and the empirical transition matrix $\widehat{P}_n\emp$ as
\begin{equation*}
    \widehat{P}_n\emp(x,x') = \begin{cases}
        N_{xx'} / N_x &\text{ if } N_x > 0 \\
        |\set{ x' \colon (x,x') \in \calE }|^{-1} &\text{ otherwise},
    \end{cases}
\end{equation*}
when $(x,x') \in \calE$, and $\widehat{P}_n\emp(x,x') = 0$ outside of $\calE$.
In addition, we introduce the finite grid of transition matrices $\calG_n(\calE) \subset \calW(\calE)$,
\begin{equation}
\label{equation:grid-class}
    \calG_n(\calE)
    \eqdef
    \left\{
        \overline{P} \in \calW(\calE) :
        \overline{P}(x,x')
        =
        \frac{m_{xx'}}{n+\deg^+(x)}, \;\; (x, x') \in \calE, \;\; 
        m_{xx'}\in \bbN, 
        \sum_{x':(x,x')\in\calE}m_{xx'}
        =
        n+\deg^+(x)
    \right\}.
\end{equation}
The estimator is defined as a rounded version of the empirical transition matrix $\widehat{P}_n\emp$ that belongs to this class. Formally, for any $(x,x') \in \calE$, let us first put
\begin{equation*}
    \widetilde{m}_{xx'}
    \eqdef
    \floor*{n\widehat{P}_n\emp(x,x')} + 1.
\end{equation*}
For any $x \in \calX$, collecting the remainder $r_x$,
\begin{equation*}
r_x
\eqdef
n+\deg^+(x)
-
\sum_{x':(x,x')\in\calE}\widetilde{m}_{xx'}
\geq 0,
\end{equation*}
we choose an arbitrary $x^\star(x)$ such that $(x,x^\star(x)) \in \calE$, and we set
\begin{equation*}
m_{xx'}
\eqdef
\begin{cases}
\widetilde{m}_{xx'} + r_x,
& x'=x^\star(x)\\
\widetilde{m}_{xx'}
& x'\neq x^\star(x).
\end{cases}
\end{equation*}
We then construct the corresponding element $\widehat{P}_n\rnd$ from the $(m_{xx'})_{(x,x') \in \calE}$, which belongs to $\calG_n(\calE)$.
\end{definition}

For a trajectory $X_0, X_1, \dots, X_n$,
it will be convenient to henceforth define the likelihood\footnote{Observe that the likelihood does not depend on the consider the distribution of the initial state.} of $P \in \calW(\calE)$ as $\calL_n(P)  \eqdef  \prod_{t=0}^{n-1} P(X_t,X_{t+1})$.
It is instructive to note that one may also consider the maximum likelihood estimator within the grid $\calG_n(\calE)$, which can be computed in at most $\bigO(n |\calE|)$ operations using a greedy approach; we refer the reader to \citet{geiger2016greedy} who explored similar ideas.
However, we will show that for our purposes, a rounded version of the empirical transition matrix will yield our upper bound.
In particular, this implies that despite the large cardinality of $\calG_n(\calE)$, the estimator in Definition~\ref{definition:estimator} can be constructed efficiently. 

\begin{proposition}[Properties]
    \label{proposition:grid-mle-properties}

\begin{itemize}
The family $\calG_n(\calE)$ and the estimator $\widehat{P}_n\rnd$ belonging to the class satisfy the following properties.
    \item[$(a)$] Cardinality bound: \begin{equation*}
    \abs{\calG_n(\calE)} =
    \prod_{x\in\calX}
    {n+\deg^+(x)-1\choose \deg^+(x)-1},
\end{equation*}
and in particular,
    \begin{equation*}
        \log \abs{\calG_n(\calE)} \leq \left(\abs{\calE}-\abs{\calX}\right)
    \log(n+\abs{\calX}).
    \end{equation*}
    \item[$(b)$] Efficient computability: given a trajectory $X_0,\ldots,X_n$, the estimator $\widehat{P}_n\rnd$ of Definition~\ref{definition:estimator} can be computed in at most time $\bigO(n + |\calE|)$.
    \item[$(c)$] Approximation property: For any trajectory $X_0, X_1, \dots, X_n$ over the graph $(\calX, \calE)$,
    \begin{equation*}
\begin{split}
    \calL_n(\widehat{P}\rnd_n)
    &\geq
    \exp\left(-\Delta^+\right)\calL_n(\widehat{P}\emp_n).
\end{split}
\end{equation*}
\end{itemize}
\end{proposition}

\begin{theorem}[Mixing-agnostic upper bounds]
\label{theorem:minimax-upper-bound}
Let $(\calX,\calE)$ be a known strongly connected digraph.
For any $\eps, \delta \in (0,1)$, if
\begin{equation*}
n
\geq
\frac{32}{\eps}
\left[
\left(|\calE|-|\calX|\right)
\log\left(\frac{64|\calE|}{\eps}\right)
+
|\calX|
\log\left(\frac{64|\calX||\calE|}{\eps}\right)
+
\log(1/\delta)
\right],
\end{equation*}
then the estimator $\widehat{P}_n\rnd$ from
Definition~\ref{definition:estimator} satisfies
\begin{equation*}
\PR[\mu_0,P]{
R_{1/2}(P,\widehat{P}_n\rnd)>\eps
}
\leq\delta
\end{equation*}
for every irreducible Markov transition matrix $P \in \calE$ and every initial distribution $\mu_0 \in \calP(\calX)$.
Furthermore, for every $n\geq2|\calX|$, every such $P$, and
every initial distribution $\mu_0 \in \calP(\calX)$,
\begin{equation*}
\E[\mu_0,P]{R_{1/2}(P,\widehat{P}\rnd_n)}
\leq
\frac{4}{n}
\left[
\left(|\calE|-|\calX|\right)\log(n+|\calX|)
+
|\calX|\log(3n|\calX|) + \frac{|\calX|}{2} + 1
\right].
\end{equation*}
\end{theorem}

\begin{proof}[Proof sketch]

We establish the upper bound by first partitioning the error event $\{R_{1/2}(P,\widehat{P}^{rnd}_n)>\eps
\}$ over the finite grid $\mathcal{G}_n(\mathcal{E})$, thus having to bound $\PR[\mu,P]{{\widehat{P}^{rnd}_n=\overline{P}}}$
uniformly over all $\overline{P} \in \mathcal{G}_n(\mathcal{E})$ with $ R_{1/2}(P,\overline{P})>\eps$. 

We continue bounding each probability by summing over sample paths, and then applying Proposition 2.1-(c) and the estimator $\widehat{P}^{rnd}_n$ 2.1 definition to derive a bound dependent of $B(P, \overline{P})$ as defined in Section 1. Since $B$ is sub-stochastic, for $n \ge |\mathcal{X}|$ we further upper-bound this quantity, eliminating the dependence on the initial distribution $\mu$ and expressing the bound in terms of the spectral radius $\rho(B)$ - a term which we also eliminate by using the inequality of (2). At last, we have the final bound over all probabilities $\PR[\mu,P]{{\widehat{P}^{rnd}_n=\overline{P}}}$, giving us in total:
\[
\PR[\mu,P]{R_{1/2}(P, \widehat{P}^{rnd}_n) > \eps} \le |\mathcal{G}_n(\mathcal{E})| \exp\left(
    \frac{\Delta^+}{2}
    + |\mathcal{X}| \log(3n|\mathcal{X}|)
    - \frac{n - |\mathcal{X}| + 1}{2}\eps
\right)
\]
We finish by noticing that the maximum out degree satisfies $\Delta^+\leq |\mathcal{X}|$, and together with the grid cardinality bound of Proposition 2.1-(a), the assumed sample size $n$ implies that \\ $n \ge \vert{}\mathcal{X}\vert{}$ and $n - |\mathcal{X}| + 1 \geq \frac{2}{\eps}\left(\log |\mathcal{G}_n(\mathcal{E})| + |\mathcal{X}|\log(3n|\mathcal{X}|) + \frac{\Delta^+}{2} + \log\frac{1}{\delta}\right)$. Substituting this inequality eventually bounds the error probability by $\delta$. As for the expectation bound, a simple tail-integration formula under the assumption $n \ge 2|\mathcal{X}|$ and usage of the probability bound results, would yield us the desired outcome.

\end{proof}

\begin{remark}
The high probability and expectation results of Theorem~\ref{theorem:minimax-upper-bound} are independent of the stationary distribution and of any mixing, hitting-time, or spectral-gap parameter of the unknown chain.
Moreover, when the connection graph is known to be dense or the set of non-null transitions is unknown, the upper bound on the sample complexity in Theorem~\ref{theorem:minimax-upper-bound} can be streamlined as follows
\begin{equation*}
    \bigO \left( \frac{\abs{\calX}^2}{\eps} \polylog(\abs{\calX}, 1/\eps, 1/\delta) \right).
\end{equation*}
\end{remark}

\section{Lower bounds}
\label{section:lower-bounds}
\begin{theorem}[Minimax lower bound]
\label{theorem:minimax-lower-bound}
Suppose that $|\calX|\geq 2$ is even and that
$\calE=\calX^2$. Let $\eps \in(0,2^{-18}]$ and
$\delta\in(0, 1/(32e))$.
If an estimator $\widehat{P}_n$ satisfies
\begin{equation*}
    \sup_{\mu_0 \in \calP(\calX), P\in\calW(\calX^2)}
    \PR[\mu_0,P]{
        R_{1/2}(P,\widehat P_n)>\eps
    }
    \leq\delta,
\end{equation*}
then necessarily
\begin{equation*}
    n
    >
    \frac{
        |\calX|^2 + \log(1/\delta)
    }{
        8192e \eps
    }.
\end{equation*}
Furthermore, for any estimator $\widehat{P}_n$,
\begin{equation*}
    \sup_{\mu_0 \in \calP(\calX), P\in\calW(\calX^2)}
    \E[\mu_0,P]{
        R_{1/2}(P,\widehat P_n)
    }
    \geq
    \frac{1}{2048e}
\min\left\{4,\frac{|\calX|^2}{n}\right\}.
\end{equation*}
\end{theorem}

\begin{proof}[Proof sketch]

Here we first prove the expectation bound by restricting the supremum to the subset of dense bi-stochastic matrices $\mathcal{B}_t(\mathcal{X}^2) = \{ P_\theta \in \mathcal{W}(\mathcal{X}^2) \colon \theta \in \Theta = \{-1, +1\}^{(|\mathcal{X}|/2) \times (|\mathcal{X}|/2)} \}$, achieved by pairing the states of $\mathcal{X}$ and applying $\pm t/|\mathcal{X}|$ perturbations (for small enough $t$) to each $2 \times 2$ block of the uniform transition matrix. Then, fixing the initial distribution $\mu_0$ to be uniform, for each transition matrix $P \in \mathcal{W}(\mathcal{X}^2)$ we consider the normalized distribution $Q(x,x') = P(x,x')/|\mathcal{X}|$. Using spectral-radius and matrix-mean inequalities, we bound the order-$1/2$ R\'enyi divergence $R_{1/2}(P_\theta, \widehat{P}_n)$ by $\frac{1}{8} H^2(Q_\theta, \widehat{Q})$, where $H^2$ is the squared Hellinger distance. Next, we apply Assouad's method to $\mathcal{B}_t(\mathcal{X}^2)$. By direct calculation, $H^2(Q_\theta, Q_{\theta'}) \ge \frac{4t^2}{|\mathcal{X}|^2} d_H(\theta, \theta')$, where $d_H$ is the Hamming distance. We also upper-bound the relative entropy between $Q_\theta$ and $Q_{\theta'}$ in terms of $t$ and $d_H(\theta, \theta')$. By uniform stationarity, this bounds the relative entropy linearly in $n$. Choosing $t$ accordingly bounds the minimax \\ $\inf_{\widehat{P}_n} \sup_{\mu_0, P} \mathbb{E}_{\mu_0, P}[R_{1/2}(P, \widehat{P}_n)]$ from below, so that for every estimator $\widehat{P}_n$,
\[
\sup_{\mu_0 \in \mathcal{P}(\mathcal{X}),\, P \in \mathcal{W}(\mathcal{X}^2)} \mathbb{E}_{\mu_0, P}\left[R_{1/2}(P, \widehat{P}_n)\right] \ge \frac{1}{2048e} \min\left\{ 4, \frac{|\mathcal{X}|^2}{n} \right\}.
\]

Furthermore, for the sample-complexity lower bound, we define the truncated Hellinger distance $H_t(Q, Q') = \min\{H(Q, Q'), t\}$, which preserves the same Hamming separation, and apply Assouad's method yet again. Splitting the resulting expectation bound and translating back via $R_{1/2}(P_\theta, \widehat{P}_n) \ge \frac{1}{8} H^2(Q_\theta, \widehat{Q})$ shows that $R_{1/2}(P_\theta, \widehat{P}_n)$ exceeds $\frac{1}{4096e}\min\{4, |\mathcal{X}|^2/n\}$ with probability at least $\frac{1}{32e}$. Since $\delta < \frac{1}{32e}$ and $\varepsilon \le 2^{-18}$, this forces $n > \frac{|\mathcal{X}|^2}{4096e\varepsilon}$. For the dependence on $\delta$, we take the opposite vertices $P_+, P_- \in \mathcal{B}_{t_\delta}(\mathcal{X}^2)$ corresponding to $\theta_\pm = (\pm 1, \dots, \pm 1)$, with $t_\delta$ decided to balance Hellinger separation against the relative entropy, and apply Le Cam's method to the Hellinger distance to get a lower bound on $n$ of $\log(1/\delta)/\varepsilon$ up to a constant. Combining both bounds gives:
\[
n > \frac{|\mathcal{X}|^2 + \log(1/\delta)}{8192e\varepsilon}.
\]

\end{proof}

\section{Proofs}
\label{section:proofs}

In this section, we flesh out the deferred proofs of the previous sections.

\subsection{Proof of Proposition~\ref{proposition:grid-mle-properties}}
\subsubsection*{$(a)$ Cardinality} For a fixed $x \in \calX$, we count the number of admissible vectors $(m_{xx'})_{x' \colon (x,x') \in \calE}$. Such a vector has to satisfy the constraint,
\begin{equation*}
    \sum_{x' \colon (x,x') \in \calE} m_{xx'} = n + \deg^+(x),
\end{equation*}
which reduces to counting the number of (non-zero) integer solutions of $\sum_{x' \colon (x,x') \in \calE} (m_{xx'} - 1) = n$,
in $\deg^+(x)$ variables.
By a classical stars and bars counting argument, there are ${n+\deg^+(x)-1\choose \deg^+(x)-1}$ such vectors.
Since the rows can be chosen independently, the total number of transition matrices in the grid is
\begin{equation*}
    \abs{\calG_n(\calE)}
    =
    \prod_{x\in\calX}
    {n+\deg^+(x)-1\choose \deg^+(x)-1}.
\end{equation*}
Since for any $m \in \bbN$, ${m \choose k}
    \leq
    m^k$, we obtain
\begin{equation*}
\begin{split}
    \log \abs{\calG_n(\calE)}
    &\leq
    \sum_{x\in\calX}
    \left(\deg^+(x)-1\right)
    \log\left(n+\deg^+(x)\right)
    \\
    &\leq
    \left(
        \sum_{x\in\calX}
        \left(\deg^+(x)-1\right)
    \right)
    \log\left(n+ \abs{\calX} \right) =
    \left(\abs{\calE}-\abs{\calX}\right)
    \log (n+ \abs{\calX} ).
\end{split}
\end{equation*}
\subsubsection*{$(b)$ Efficient computability}
It is straightforward to verify that an implementation based on adjacency lists
takes $\bigO(n + |\calE|)$ time overall. 
\subsubsection*{$(c)$ Approximation property}
By construction, $m_{xx'}\geq n\widehat{P}_n\emp(x,x')$ for every $(x,x')\in\calE$, and in turn,
\begin{equation}
\label{equation:grid-multiplicative-approximation}
\begin{split}
    \widehat{P}_n\rnd(x,x')
    &\geq
    \frac{n}{n+\deg^+(x)}\widehat{P}_n\emp(x,x') \geq
    \frac{n}{n+\Delta^+}\widehat{P}_n\emp(x,x').
\end{split}
\end{equation}
It follows from the Definition~\ref{definition:estimator} of likelihood that
\begin{equation*}
\begin{split}
    \calL_n(\widehat{P}_n\rnd)
    &\geq
    \left(
        \frac{n}{n+\Delta^+}
    \right)^n
    \calL_n(\widehat{P}_n\emp) \\ 
    &=
    \exp\left(
        -n\log\left(
            1+\frac{\Delta^+}{n}
        \right)
    \right)
    \calL_n(\widehat{P}_n\emp) \geq
    \exp\left(-\Delta^+\right)\calL_n(\widehat{P}_n\emp),
\end{split}
\end{equation*}
where we relied on the inequality $u \geq 0 \implies \log(1+u)\leq u$.
\qed

\subsection{Proof of Theorem~\ref{theorem:minimax-upper-bound}}
We say that $B$ is a sub-stochastic matrix when  $B \geq 0$ entry-wise and $\nrm{B}_\infty \leq 1$. The proof of the upper bounds will rely on the following linear algebra lemma.

\begin{lemma}[Corollary of {\citet[Theorem~2]{henrici1962}}]
\label{lemma:linear-algebra-bound}
    Let $d \geq 2$, and let $B$ be a sub-stochastic $d \times d$ matrix.
For any
    $\mu \in \calP(\calX)$ and any $n \geq d$, it holds that
\begin{equation}
\mu \trn B^n 1
\leq
(3nd)^d \rho(B)^{n-d+1},
\end{equation}
where $\rho(B)$ is the spectral radius of $B$.
\end{lemma}

\begin{proof}
Let us first assume that $\rho(B) > 0$.
    Since $B$ is sub-stochastic,
    \begin{equation*}
        \nrm{B}_2 \leq \sqrt{\nrm{B}_1 \nrm{B}_\infty} \leq \sqrt{d}.
    \end{equation*}
    We introduce the Schur decomposition of $B$, $B = U (D + T) U^{-1}$,
where $D$ is diagonal, $T$ is strictly upper triangular, and $U$ is unitary. Note that $B$ and $D$ have the same spectrum, hence $\rho(B) = \|D\|_2$. Furthermore, since $U$ is unitary, $\|B\|_2 = \|D + T\|_2 \leq \sqrt{d}$, thus 
\begin{equation*}
 \|T\|_2 = \|(T + D) - D\|_2 \leq \|T + D\|_2 + \|D\|_2 \leq \sqrt{d} + 1.   
\end{equation*}
We follow the argument in \citet[Theorem~2,~(2.2)]{henrici1962},
of which we flesh out the detail below for convenience of the reader.
Expanding $(D+T)^n$ according to the number of occurrences of $T$, we obtain
\begin{equation*}
\begin{split}
(D+T)^n
={}&
\underbrace{D^n}_{0\text{ factors }T}
\\
&+
\underbrace{
\left(
D^{n-1}T
+
D^{n-2}TD
+
\cdots
+
TD^{n-1}
\right)
}_{1\text{ factor }T}
\\
&+
\underbrace{
\left(
D^{n-2}TT
+
D^{n-3}TDT
+
D^{n-3}TTD
+
\cdots
\right)
}_{2\text{ factors }T}
\\
&+\cdots+
\underbrace{
\left(
\text{all products containing exactly $d$ factors $T$}
\right)
}_{= 0}
+ \underbrace{\cdots}_{= 0} .
\end{split}
\end{equation*}
Indeed, since $D$ is diagonal and $T$ is strictly upper triangular, each occurrence of $T$ moves a nonzero entry at least one diagonal above the main diagonal. Consequently, every product containing at least $d$ factors $T$ vanishes.
Therefore, only terms containing at most $d-1$ factors $T$ remain.
Consequently, by sub-multiplicativity of the spectral norm, we obtain 
\begin{equation*}
\begin{split}
    \nrm{B^n}_2 &= \nrm{(D + T)^n}_2 \leq \sum_{k=0}^{d-1} {n \choose k} \nrm{D}_2^{n - k} \nrm{T}_2^k \\ 
    &\leq \sum_{k=0}^{d - 1} {n \choose k} \rho(B)^{n - k} (\sqrt{d} + 1)^k \leq d n^{d-1} \rho(B)^{n - d + 1} (\sqrt{d} + 1)^{d-1}. \\
\end{split}
\end{equation*}
As a result,
\begin{equation*}
    \begin{split}
        \mu \trn B^n 1
 &= \nrm{\mu \trn B^n 1}_2 \leq \nrm{\mu}_2 \nrm{B^n}_2 \nrm{1}_2 \leq d n^{d-1} \rho(B)^{n - d + 1} (\sqrt{d} + 1)^{d-1} \sqrt{d} \leq (3nd)^d \rho(B)^{n - d + 1}, \\
    \end{split}
\end{equation*}
where for the last inequality, we used the fact that for $d \geq 2$ and $n \geq d$, $d
(n(\sqrt d+1))^{d-1} \sqrt d
\leq
(3nd)^d$.
In the case where $\rho(B) = 0$, we also have $D = 0$, and $T^d = 0$ since $T$ is strictly upper triangular. Consequently,
$B^d = 0$ and the claim holds for $n \geq d$.
\end{proof}

\begin{proposition}[Exponential inequality]
\label{proposition:exponential-inequality}
Let $P \in \calW(\calE)$ and let $\widehat{P}\rnd_n$ be the rounded estimator in Definition~\ref{definition:estimator}. Then, for every initial distribution $\mu_0 \in \calP(\calX)$, every $n \geq \abs{\calX}$, and every $\eps > 0$, it holds that
\begin{equation*}
\label{equation*}
\PR[\mu_0,P]{
R_{1/2}(P,\widehat{P}\rnd_n) > \eps
}
\leq
\exp\left(
\Lambda_n(\calE)
-
\frac{n-\abs{\calX}+1}{2} \eps
\right),
\end{equation*}
where
\begin{equation*}
\label{equation*}
\Lambda_n(\calE)
\eqdef
\log \abs{\calG_n(\calE)}
+
\abs{\calX}\log(3n \abs{\calX})
+
\frac{\Delta^+}{2}.
\end{equation*}
\end{proposition}

\begin{proof}
Let $P \in \calW(\calE)$ and a trajectory $X_0, X_1, \dots, X_n \sim P$.
Let us fix a particular $\overline{P}\in\calG_n(\calE)$. On the event where
$\{\widehat{P}\rnd_n=\overline{P}\}$, Proposition~\ref{proposition:grid-mle-properties}-(c) and optimality of empirical likelihood imply that,
\begin{equation*}
\begin{split}
    \calL_n(\overline{P})
    &=
    \calL_n(\widehat{P}\rnd_n) \geq
    \exp\left(-\Delta^+\right) \calL_n(\widehat{P}\emp_n) \geq
    \exp\left(-\Delta^+\right)\calL_n(P).
\end{split}
\end{equation*}
Hence, on this event, it holds that
\begin{equation}
\label{equation:event-inequality}
    \calL_n(P)
    \leq
    \exp\left(\frac{\Delta^+}{2}\right)
    \sqrt{\calL_n(P)\calL_n(\overline{P})}.
\end{equation}
It follows that,
\begin{equation*}
\begin{split}
    &\PR[\mu_0,P]{
        R_{1/2}(P,\widehat{P}\rnd_n)>\eps
    } \\
    &=
    \sum_{\substack{
        \overline{P}\in\calG_n(\calE):
        \\
        R_{1/2}(P,\overline{P})>\eps
    }}
    \PR[\mu_0,P]{\widehat{P}\rnd_n=\overline{P}} =
    \sum_{\substack{
        \overline{P}\in\calG_n(\calE):
        \\
        R_{1/2}(P,\overline{P})>\eps
    }} \sum_{ \substack{x_0, \dots, x_n \in \calX^{n+1} \\ \widehat{P}\rnd_n(x_0, \dots, x_n) =\overline{P} } }
    \mu_0(x_0) \prod_{t=0}^{n-1} P(x_t, x_{t+1}) \\
    &\stackrel{(i)}{\leq}\sum_{\substack{
        \overline{P}\in\calG_n(\calE):
        \\
        R_{1/2}(P,\overline{P})>\eps
    }}
    \exp\left(\frac{\Delta^+}{2}\right)
    \sum_{x_0,\ldots,x_n \in \calX^{n+1}}
    \mu_0(x_0)
    \prod_{t=0}^{n-1}
    \sqrt{
        P(x_t,x_{t+1})
        \overline{P}(x_t,x_{t+1})
    } \\
    &\stackrel{(ii)}{=} \sum_{\substack{
        \overline{P}\in\calG_n(\calE):
        \\
        R_{1/2}(P,\overline{P})>\eps
    }} \exp\left(\frac{\Delta^+}{2}\right) \mu_0\trn B(P,\overline{P})^n 1 \\
    &\stackrel{(iii)}{\leq} \sum_{\substack{
        \overline{P}\in\calG_n(\calE):
        \\
        R_{1/2}(P,\overline{P})>\eps
    }}  \exp\left(\frac{\Delta^+}{2}\right) (3n\abs{\calX})^{\abs{\calX}}
    \rho\bigl(B(P,\overline{P})\bigr)^{n-\abs{\calX}+1} \\
    &\stackrel{(iv)}{=} \sum_{\substack{
        \overline{P}\in\calG_n(\calE):
        \\
        R_{1/2}(P,\overline{P})>\eps
    }}  \exp\left(\frac{\Delta^+}{2} + 
        \abs{\calX} \log(3n \abs{\calX})
        -
        \frac{n-\abs{\calX}+1}{2}
        R_{1/2}(P,\overline{P})
    \right) \\
    &\stackrel{(v)}{\leq}
    \abs{\calG_n(\calE)}
    \exp\left(
        \frac{\Delta^+}{2}
        +
        \abs{\calX} \log(3n \abs{\calX} )
        -
        \frac{n- \abs{\calX} +1}{2}\eps
    \right),
\end{split}
\end{equation*}
where $(i)$ follows from \eqref{equation:event-inequality}, $(ii)$ involving $B(P, \overline{P})$ defined in Section~\ref{section:introduction}, can be verified by direct computation
(refer for instance to \citet[Eq.~(19)]{kazakos1978bhattacharyya}  \citet[Eq.~(1)]{rached2001renyi} or \citet[Lemma~5]{pmlr-v75-daskalakis18a}), $(iii)$ is an application of Lemma~\ref{lemma:linear-algebra-bound} for $n \geq \abs{\calX}$, $d = \abs{\calX}$ and sub-stochastic $B(P, \overline{P})$, $(iv)$ follows from \eqref{equation:renyi-half-rate},
and $(v)$ stems from the cardinality bound of Proposition~\ref{proposition:grid-mle-properties},
hence the claimed proposition holds.
\end{proof}

Since $\Delta^+\leq \abs{\calX}$
and from Proposition~\ref{proposition:grid-mle-properties}-$(a)$, $\Lambda_n(\calE)$ defined in Proposition~\ref{proposition:exponential-inequality} satisfies,
\begin{equation*}
\begin{split}
\Lambda_n(\calE)
&=
\log \abs{\calG_n(\calE)}
+
\abs{\calX}\log(3n \abs{\calX})
+
\frac{\Delta^+}{2} \\
&\leq \left(\abs{\calE}-\abs{\calX}\right)\log(n+\abs{\calX})
    +
    \abs{\calX}\log(3n \abs{\calX})
    +
    \frac{\abs{\calX}}{2}.
\end{split}
\end{equation*}
For the high-probability bound in Theorem~\ref{theorem:minimax-upper-bound}, under the condition
that $n \geq \abs{\calX}$, and
\begin{equation*}
    n-\abs{\calX}+1
    \geq
    \frac{2}{\eps}
    \left(
        \Lambda_n(\calE)
        +
        \log\frac{1}{\delta}
    \right),
\end{equation*}
the high-probability claim holds for the explicit sample size bound by solving the corresponding logarithmic inequality. On the other hand, the bound on the expected rate in Theorem~\ref{theorem:minimax-upper-bound}
stems from the tail-integration formula for $n \geq 2 |\calX|$,
\begin{equation*}
\begin{split}
    \E[\mu_0,P]{R_{1/2}(P,\widehat{P}\rnd_n)}
    &=
    \int_0^\infty
    \PR[\mu_0,P]{R_{1/2}(P,\widehat{P}\rnd_n)> \eps} d\eps
    \\
    &\leq
    \int_0^{\frac{2\Lambda_n(\calE)}{n-\abs{\calX}+1}}1 d\eps
    +
    \int_{\frac{2\Lambda_n(\calE)}{n-\abs{\calX}+1}}^{\infty}
    \exp\left(
        \Lambda_n(\calE)- \frac{n- \abs{\calX} + 1}{2} \eps
    \right) d \eps
    \\
    &=
    \frac{2\Lambda_n(\calE)}{n-\abs{\calX}+1}
    +
    \frac{2}{n-\abs{\calX}+1}
    \exp\left(
        \Lambda_n(\calE)- \frac{n-\abs{\calX}+1}{2} \frac{2\Lambda_n(\calE)}{n-\abs{\calX}+1}
    \right) \\
    &=
    2 \frac{\Lambda_n(\calE)+1}{n-\abs{\calX}+1} \leq \frac{4}{n} (\Lambda_n(\calE)+1).
\end{split}
\end{equation*}

\qed

\subsection{Proof of Theorem~\ref{theorem:minimax-lower-bound}}
The proof of the theorem will rely on the following technical lemma, which relates the R\'enyi divergence rate to an average Hellinger distance taken over states.
\begin{lemma}
\label{lemma:comparison-row-wise-hellinger}
Let $P$ and $\overline P$ be transition matrices on a finite
state space $\calX$. Suppose that there exist a probability
distribution $\nu \in \calP(\calX)$ and $\alpha \in (0,1]$ such that for any $x,x' \in \calX$, $P(x,x') \geq \alpha \nu(x')$.
Then
\begin{equation*}
    R_{1/2}(P,\overline P)
    \geq
    \frac{\alpha}{4}
    \sum_{x \in \calX} \nu(x)
    \sum_{x' \in \calX}
    \left(
        \sqrt{P(x,x')}
        -
        \sqrt{\overline P(x,x')}
    \right)^2.
\end{equation*}
\end{lemma}

\begin{proof}
Throughout this proof, matrix and vector inequalities are
entry-wise. Consider the entry-wise geometric and arithmetic means of $P$ and $\overline{P}$, namely
\begin{equation*}
    B
    = B(P, \overline{P}) = 
    \sqrt{P \odot \overline P},
    \qquad
    S = S(P, \overline{P}) = \frac{P+\overline P}{2}.
\end{equation*}
From the arithmetic--geometric mean inequality, immediately $0 \leq B \leq S$. Moreover, since $S$ is row-stochastic, $B 1 \leq 1$. We define the nonnegative vector $h = 1 - B1$, that is
\begin{equation*}
\begin{split}
    h(x)
    &\eqdef
    1- \sum_{x' \in \calX} B(x,x') =
    \frac{1}{2}
    \sum_{x' \in \calX}
    \left(
        \sqrt{P(x,x')}
        -
        \sqrt{\overline P(x,x')}
    \right)^2.
\end{split}
\end{equation*}
Since $B \leq S$ and $B 1 \geq 0$, we have $B^2  1 \leq SB 1 = S(1-h) = 1-Sh$, 
while the minorization assumption implies that for all $x,x' \in \calX$, $S(x,x')
    \geq
     P(x,x') /2
    \geq
    \alpha \nu(x') / 2$.
Since $h$ is nonnegative, it follows that
\begin{equation*}
    Sh
    \geq
    \frac{\alpha}{2}
    \left(
        \sum_{x \in \calX}\nu(x)h(x)
    \right) 1, \qquad \text{ and consequently, } \qquad B^2 1
    \leq
    \left(
        1-\frac{\alpha}{2}
        \sum_{x \in \calX}\nu(x)h(x)
    \right) 1.
\end{equation*}
Furthermore, since the spectral radius is bounded by the largest row sum,
\begin{equation*}
\begin{split}
    \rho(B)^2
    &=
    \rho(B^2) \leq
    \max_{x \in \calX}
    \left(B^2 1\right)(x) \leq
    1-\frac{\alpha}{2}
    \sum_{x \in \calX}\nu(x)h(x).
\end{split}
\end{equation*}
If $\rho(B)=0$, then $R_{1/2}(P,\overline P)=+\infty$,
and the inequality is trivial.
Otherwise when $\rho(B) > 0$, using $-\log u \geq 1-u$ for $u>0$, we obtain
\begin{equation*}
\begin{split}
    R_{1/2}(P,\overline P)
    &=
    -\log\left(\rho(B)^2\right) \geq
    1-\rho(B)^2 \geq
    \frac{\alpha}{2}
    \sum_{x \in \calX}\nu(x)h(x)
    \\
    &=
    \frac{\alpha}{4}
    \sum_{x \in \calX}\nu(x)
    \sum_{x' \in \calX}
    \left(
        \sqrt{P(x,x')}
        -
        \sqrt{\overline P(x,x')}
    \right)^2.
\end{split}
\end{equation*}
\end{proof}

Moving on to the proof of Theorem~\ref{theorem:minimax-lower-bound}, 
let us henceforth fix $t\in(0,1/2]$.  Since $|\calX|$ is even, we can re-label the states as
\begin{equation*}
    \calX=\{x_1^0,x_1^1,\ldots,x_{|\calX|/2}^0,x_{|\calX|/2}^1\}.
\end{equation*}
We introduce a large family of bi-stochastic\footnote{A row stochastic matrix is called bi-stochastic whenever its transpose is also row stochastic.} perturbations of the uniform transition matrix.
\begin{definition}[Family $\calB_t(\calX^2)$ of dense bi-stochastic matrices]
    \begin{equation*}
        \calB_t(\calX^2) = \set{ P_\theta \in \calW(\calX^2) \colon \theta \in \Theta = \set{-1, +1}^{(|\calX|/2) \times (|\calX|/2)} },
    \end{equation*}
    where for $\theta \in \{-1, +1\}^{(|\calX|/2) \times (|\calX|/2)}$, $P_\theta$ is the block matrix
    \begin{equation*}
        P_\theta = \begin{pmatrix}
        & \vdots & \\
       \hdots & P_{\theta_{rs}} & \hdots \\
        & \vdots & 
        \end{pmatrix}_{(r,s) \in \set{1, \dots, |\calX|/2}^2},
    \end{equation*}
    where block $(r,s)$ describes
the transition probabilities from the pair
$\{x_r^0,x_r^1\}$ to the pair $\{x_s^0,x_s^1\}$, 
\begin{equation*}
    P_{\theta_{rs}} = \begin{pmatrix}
        P_\theta(x_r^0,x_s^0) & P_\theta(x_r^0,x_s^1)\\
        P_\theta(x_r^1,x_s^0) & P_\theta(x_r^1,x_s^1)
    \end{pmatrix}
    =
    \frac{1}{|\calX|}
    \begin{pmatrix}
        1+t\theta_{rs} & 1-t\theta_{rs}\\
        1-t\theta_{rs} & 1+t\theta_{rs}
    \end{pmatrix},
    \qquad 1\leq r,s\leq |\calX|/2.
\end{equation*}
\end{definition}
Observe that for the specified range of $t$, all entries of members of $\calB_t(\calX^2)$ lie in $[1/(2|\calX|),3/(2|\calX|)]$.
Write $Q_\theta(x,x')=P_\theta(x,x')/|\calX|$,
and let $\mathbb P_\theta$ denote the law of
$X_0,\ldots,X_n$ when $X_0\sim u$ and the transition
matrix is $P_\theta$.
For $\theta,\theta'\in\Theta$, it will be convenient to introduce the Hamming distance between $\theta$ and $\theta'$,
\begin{equation*}
    d_H(\theta,\theta')
    \eqdef
    \sum_{r,s=1}^{|\calX|/2}
    1 \set{\theta_{rs} \neq \theta'_{rs}}.
\end{equation*}
For transition matrices $P_\theta, P_{\theta'} \in \calB_t(\calX^2)$, we define
\begin{equation*}
    Q_\theta(x,x')
    \eqdef
    u(x)P_\theta(x,x')
    =
    \frac{P_\theta(x,x')}{|\calX|}, \qquad Q_{\theta'}(x,x')
    \eqdef
    u(x)P_{\theta'}(x,x')
    =
    \frac{P_{\theta'}(x,x')}{|\calX|}.
\end{equation*}
Observe that both $Q_\theta$ and $Q_{\theta'}$ define probability measures on $\calX^2$, with Hellinger divergence
\begin{equation*}
    H^2(Q_\theta, Q_{\theta'})
    \eqdef
    \sum_{x,x'\in\calX}
    \left(
        \sqrt{Q_\theta(x,x')}
        -
        \sqrt{Q_{\theta'}(x,x')}
    \right)^2.
\end{equation*}
By application of Lemma~\ref{lemma:comparison-row-wise-hellinger} with $\alpha = 1/2$ and
$\nu(x)= u(x) = 1/|\calX|$ for all $x \in \calX$, we obtain
\begin{equation*}
    R_{1/2}(P_\theta, P_{\theta'})
    \geq
    \frac18 H^2(Q_\theta, Q_{\theta'}),
\end{equation*}
and direct calculations yield a separation of members of $\calB_t(\calX^2)$ in the Hellinger sense,
\begin{equation}
\label{equation:lower-bound-edge-separation}
\begin{split}
    H^2(Q_\theta,Q_{\theta'})
    &=
    \frac{4}{|\calX|^2}
    \left(
        \sqrt{1+t}-\sqrt{1-t}
    \right)^2
    d_H(\theta,\theta') \geq
    \frac{4t^2}{|\calX|^2}
    d_H(\theta,\theta'),
\end{split}
\end{equation}
where the second inequality follows from
\begin{equation*}
    \left(
        \sqrt{1+t}-\sqrt{1-t}
    \right)^2 = \frac{4 t^2}{\left(
        \sqrt{1+t} + \sqrt{1-t}
    \right)^2} \geq t^2.
\end{equation*}
Furthermore, the chain rule for relative entropy yields
\begin{equation}
\label{equation:lower-bound-trajectory-kl}
\begin{split}
    \kl{\mathbb P_\theta}{\mathbb P_{\theta'}}
    &=
    n\kl{Q_\theta}{Q_{\theta'}}
    =
    \frac{4nt}{|\calX|^2}
    \log\left(\frac{1+t}{1-t}\right)
    d_H(\theta,\theta')
    \leq
    \frac{16nt^2}{|\calX|^2}
    d_H(\theta,\theta'),
\end{split}
\end{equation}
where we used
$\log((1+t)/(1-t))\leq 4t$ for $t\leq 1/2$.

\begin{theorem}[Assouad's method {\citep[Theorem~2.12]{tsybakov2009}}]
\label{theorem:assouad-method}
    Let $\calH_N=\{-1,1\}^N$, and let $\mathbb P_\tau$ be the
    law under $\tau\in\calH_N$.
    Let $\theta_\tau$ be the corresponding parameter living in a metric
    space $(\Theta,d)$.
    Suppose that, for some $s>0$,
    \begin{equation*}
        d^2(\theta_\tau,\theta_{\tau'})
        \geq s\,d_H(\tau,\tau')
        \qquad\text{for all }\tau,\tau'\in\calH_N.
    \end{equation*}
    Suppose also that
    \begin{equation*}
        \kl{\bbP_\tau }{\bbP_{\tau'}}
        \leq \beta
        \qquad \text{whenever }d_H(\tau,\tau')=1.
    \end{equation*}
    Then
    \[
        \inf_{\widehat\theta}\max_{\tau\in\calH_N}
        \mathbb E_\tau\left[d^2(\theta_\tau,\widehat\theta)\right]
        \geq \frac{sN}{16}\exp(-\beta),
    \]
    where the infimum is taken over all measurable estimators $\widehat\theta$ taking values in $\Theta$.
\end{theorem}
The minimax risk can be lower bounded as follows,
\begin{equation*}
\begin{split}
    \inf_{\widehat{P}} \sup_{\mu \in \calP(\calX), P \in \calW(\calX^2)}
    \E[\mu, P]{
        R_{1/2}(P,\widehat{P})
    }
    &\stackrel{(i)}{\geq} \inf_{\widehat{P}} \max_{P \in \calB_t(\calX^2)}
    \E[u,P]{
        R_{1/2}(P,\widehat{P})
    } \\
    &\stackrel{(ii)}{\geq} \frac{1}{8} \inf_{\widehat{P}} \max_{\theta}
    \E[u,P_\theta]{
        H^2(Q_\theta,\widehat{Q})
    } \\
    &\stackrel{(iii)}{\geq} \frac{t^2}{128} \exp \left( - \frac{16 n t^2}{|\calX|^2} \right) \geq \frac{1}{2048e} \min \set{ 4, \frac{|\calX|^2}{n} },
\end{split}
\end{equation*}
where $(i)$ stems from taking the supremum over the smaller set $\calB_t(\calX^2)$, and $(ii)$ is an application of Lemma~\ref{lemma:comparison-row-wise-hellinger}, and $(iii)$ is the application of Assouad's method (Theorem~\ref{theorem:assouad-method}) with
\begin{equation*}
   d^2 = H^2,\qquad  N = \frac{|\calX|^2}{4}, \qquad s = \frac{4 t^2}{|\calX|^2}, \qquad \beta = \frac{16 n t^2}{|\calX|^2}, \qquad t
    =
    \min\left\{
        \frac{1}{2},
        \frac{|\calX|}{4\sqrt n}
    \right\}.
\end{equation*}
For the lower bound on the sample complexity, we define the truncated Hellinger distance
\begin{equation*}
    H_t(Q,Q')=\min\{H(Q,Q'),t\}.
\end{equation*}
The separation property at \eqref{equation:lower-bound-edge-separation} implies $H_t^2(Q_\theta,Q_{\theta'})
    \geq \frac{4t^2}{|\calX|^2}d_H(\theta,\theta')$.
Applying Theorem~\ref{theorem:assouad-method} with the metric $H_t$
gives, for every estimator $\widehat P$, a vertex $\theta$ such that
\begin{equation*}
    \E[u,P_\theta]{
        \min\{H^2(Q_\theta,\widehat Q),t^2\}
    }
    \geq \frac{t^2}{16e}.
\end{equation*}
Splitting the expectation at $t^2/(32e)$ therefore gives
\begin{equation*}
    \frac{t^2}{16e}
    \leq \frac{t^2}{32e}
    +t^2\PR[u,P_\theta]{
        H^2(Q_\theta,\widehat Q)>\frac{t^2}{32e}
    }.
\end{equation*}
Consequently, using $R_{1/2}(P_\theta,\widehat P)
\geq H^2(Q_\theta,\widehat Q)/8$, we obtain
\begin{equation*}
    \inf_{\widehat P}\max_{\theta\in\Theta}
    \PR[u,P_\theta]{
        R_{1/2}(P_\theta,\widehat P)
        >
        \frac{1}{4096e}
        \min\left\{4,\frac{|\calX|^2}{n}\right\}
    }
    \geq \frac{1}{32e}.
\end{equation*}
Finally, for the lower bound involving the confidence parameter $\delta$, we let $t_\delta^2 = \frac{1}{8} \min \set{ 1, \frac{\log(1/ \delta)}{n} }$ and $P_+$ and $P_-$ be the vertices of $\calB_{t_\delta}(\calX^2)$
with $\theta_+ = (1, \dots, 1)$ and $\theta_- = (-1, \dots, -1)$, respectively.
Since  $d_H(\theta_+, \theta_-) = |\calX|^2/4$,
\eqref{equation:lower-bound-edge-separation} and
\eqref{equation:lower-bound-trajectory-kl} give
\begin{equation*}
    H^2(Q_+,Q_-)\geq t_\delta^2,
    \qquad
    \kl{\mathbb P_+}{\mathbb P_-}\leq 4nt_\delta^2,
\end{equation*}
and the claim follows by the two-point Le Cam method applied to the Hellinger distance
\citep[Theorem~2.2(iii)]{tsybakov2009}.

\qed


\bibliography{bibliography}
\bibliographystyle{abbrvnat}

\end{document}